\documentclass[12pt]{amsart}
\usepackage{amscd}
\usepackage{amssymb}
\usepackage{a4wide}
\usepackage{amstext}
\usepackage{amsthm}
\usepackage{mathrsfs}
\usepackage{relsize}

\usepackage{tikz}
\usepackage{float}
\DeclareGraphicsExtensions{.pdf,.png,.jpg}
\usetikzlibrary{graphs}
\usetikzlibrary{arrows,positioning,calc}

\usepackage[final]{hyperref}
\hypersetup{unicode= false, colorlinks=true, linkcolor=blue,
anchorcolor=blue, citecolor=green, filecolor=red, menucolor=blue,
pagecolor=blue, urlcolor=blue} 
\numberwithin{equation}{section}

\newcommand{\D}{\mathbb{D}}
\newcommand{\T}{\mathbb{T}}

\renewcommand{\phi}{\varphi}

\newcommand{\N}{\mathbb{N}}

\newtheorem{Thm}{Theorem}[section]
\newtheorem{theorem}[Thm]{Theorem}
\newtheorem{lemma}[Thm]{Lemma}

\newtheorem{remark}[Thm]{Remark}

\def\Re{\mathop{\rm Re}\nolimits}
\def\Im{\mathop{\rm Im}\nolimits}

\begin{document}
\sloppy

\title[Sharp estimates of norms of finite Blaschke products in Bloch and Besov spaces]{Sharp estimates of norms of finite Blaschke products \\
in Bloch and Besov spaces}

\author{A.\,D. Baranov, A.\,Yu. Dyutin, I.\,R. Kayumov, S.\,R. Nasyrov}

\date{}

\thanks{The work of A.\,Yu. Dyutin, I.\,R. Kayumov, and S.\,R. Nasyrov in Section 2 is supported by
the Russian Science Foundation (grant no. 23-11-00066-P, https://rscf.ru/project/23-11-00066-P/). }

 %\\
%${}^{\mathbf{*}}$ Corresponding author}

\begin{abstract} It is known that the Bloch norm of a finite Blaschke product is bounded from below by some universal 
positive constant. We show that the best possible constant is $2/e$, while the minimum of the Bloch norm
over all Blaschke products of degree $n$ is attained on $n$\,th powers of automorphisms of the disc. 
We also find asymptotically sharp estimates for the norms of finite Blaschke products in Besov spaces.
\end{abstract}

\maketitle

\section{Introduction}

Estimates of norms of finite Blaschke products in various spaces of analytic functions were extensively studied for decades.
However it seems that   there are still some natural open questions in this area. In this note we will discuss estimates of the norms of finite Blaschke products in the Bloch and Besov spaces.

Let $\D$ be the unit disc centered at the origin, $\mathbb{T}=\partial{\D}$.  Denote by $\mathcal{B}$ the Bloch space in $\D$ that is the space of all analytic functions
 with finite seminorm $\|f\|_{\mathcal{B}}  = \sup_{z\in \D} (1-|z|^2)|f'(z)|$.
 It is obvious from the Schwartz--Pick inequality that $\|B\|_{\mathcal{B}}  \le 1$.

Arazy, Fisher and Peetre noted in \cite{afp} that  there exists an absolute positive constant $c>0$ such that
$$
\sup_{z\in \D} (1-|z|^2)|B'(z)| \ge c
$$
 for any finite Blaschke product $B$ where $c$ does not depend on the degree of $B$.
 This is in contrast with the results of Aleksandrov, Anderson and Nicolau \cite{aan}
 which show that in the case of infinite Blaschke products there is no such positive $c$.

 The proof of Arazy, Fisher and Peetre was based on the duality and did not provide the explicit value of $c$.
 Two different proofs of this fact giving explicit estimates on $c$ were given by the authors in
 \cite{bkn}. The best estimate established in \cite{bkn} is $c\ge 0.695$. On the other hand note
 that for $B(z) = z^n$ one has
 \begin{equation}
 \label{Mn}
 M_n = \sup_{z\in \D} (1-|z|^2)|B'(z)|  = \frac{2n}{n+1}\Big(\frac{n-1}{n+1}\Big)^{(n-1)/2} \to\frac{2}{e},
 \end{equation}
 whence $c\le 2/e <0.736$. 
It was conjectured in \cite{bkn} that the value $c=2/e$ is sharp. 
Our first main result says that the function $z^n$ (and all functions of the form
 $\big( \frac{z-a}{1-\bar a z} \big)^n$, $a\in \D$) is indeed the extremal one and, consequently, 
$c=2/e$. Let 
$$
L=\{|B(z)|=\rho_n\},\quad \text{where}\quad \rho_n=\left(\frac{n-1}{n+1}\right)^{n/2},
$$
be a lemniscate of $B$.

 \begin{theorem}
\label{T1}
For any finite Blaschke product $B$ of degree $n$ one has
\begin{equation}
\label{Mn1}
\sup_{z\in \D} (1-|z|^2)|B'(z)| \ge M_n.
\end{equation}
The equality  in \eqref{Mn1}  holds if and only if $B(z) = \big( \frac{z-a}{1-\bar a z} \big)^n$ for some $a\in \D$
up to a multiplicative unimodular constant. In this case, $(1-|z|^2)|B'(z)| = M_n$ if and only if $z\in L$. 
Otherwise, we have 
\begin{equation}
\label{Mn}
\max_{z\in L} (1-|z|^2)|B'(z)| > M_n.
 \end{equation}
 \end{theorem}

Next we discuss the problem about the norms of finite Blaschke products in Besov spaces.
Let  $1\le p,q\le \infty$ and $s\ge 0$. Choose  $m\in \N$ such that $m>s$.
The Besov space  $\mathcal{B}_{p,q}^s$, $1\le q <\infty$, is defined as the set of all functions analytic in the unit disc $\D$
for which
$$
\|f\|_{\mathcal{B}_{p,q}^{s}}= \left(\int_{0}^{1} (1-\rho)^{q(m-s)-1} \|f^{(m)}_{\rho}\|_{L^{p}
(\mathbb{T})}^q {\rm d}\rho\right)^{1/q} <\infty.
$$
Here $f_\rho(z) = f(\rho z)$.
The norm in $\mathcal{B}_{p,q}^s$ is then given by
$\sum_{j=0}^{m-1}|f^{(j)}(0)| + \|f\|_{\mathcal{B}_{p,q}^{s}}$.
The choice of $m>s$ is not essential, all these norms are equivalent. We always assume that $m=[s]+1$.

Analogously, for $q=\infty$ one defines
$$
\|f\|_{\mathcal{B}_{p,\infty}^{s}}=  \sup_{0<\rho <1} (1-\rho)^{m-s}\|f^{(m)}_\rho\|_{L^{p}(\mathbb{T})}.
$$
In the special case $s=0$ we take $m=1$:
$$
\|f\|_{\mathcal{B}_{p,q}^{0}}= \left(\int_{0}^{1} (1-\rho)^{q-1} \|f'_{\rho}\|_{L^{p}
(\mathbb{T})}^q {\rm d}\rho\right)^{1/q}, \qquad 1\le q<\infty,
$$
$$
\|f\|_{\mathcal{B}_{p,\infty}^{0}} = \sup_{0<\rho <1} (1-\rho)\|f'_\rho\|_{L^{p}(\mathbb{T})}.
$$
Note that $\mathcal{B}_{\infty,\infty}^{0}$ coincides with Bloch space $\mathcal{B}$.

For a given Besov space  $\mathcal{B}_{p,q}^s$ we consider the quantities
 $$
 s_n(\mathcal{B}_{p,q}^s) = \sup\big\{\|B\|_{\mathcal{B}_{p,q}^s}: \ B \text{ -- Blaschke product}, \ {\rm deg}\, B=n \big\},
 $$
 $$
 t_n(\mathcal{B}_{p,q}^s) = \inf\big\{\|B\|_{\mathcal{B}_{p,q}^s}: \ B \text{ -- Blaschke product}, \ {\rm deg}\, B=n \big\},
 $$
 which measure the optimal growth and decay of norms of Blaschke products in  $\mathcal{B}_{p,q}^s$.

For a number of values of parameters $p,q,s$ the values $ s_n(\mathcal{B}_{p,q}^s)$
and $ t_n(\mathcal{B}_{p,q}^s)$ are well understood. Here is a list of some known results.
In what follows we write $U(n)\lesssim V(n)$ if
there is a constant $C$ (depending, possibly on $p,q,s$) such that $U(n)\leq CV(n)$ holds for all $n$
in the set in question. We write $U(n)\asymp V(n)$ if both $U(n)\lesssim V(n)$ and
$V(n)\lesssim U(n)$.

\begin{itemize}
\item
$s_n(\mathcal{B}_{p,p}^{1/p}) \asymp t_n(\mathcal{B}_{p,p}^{1/p}) \asymp n^{1/p}$, $p \ge 1$. Note that for $p>1$
  $$
\|f\|_{\mathcal{B}_{p,p}^{1/p}} \asymp \left( \int_{\D} |B'(z)|^p (1-|z|)^{p-2}\, dA(z)\right)^{1/p},
  $$
  where $dA = \frac{dxdy}{\pi}$ stands for the planar Lebesgue measure.
  The upper estimate is a special case of Peller's inequality for rational functions \cite{pel}, while the lower estimate is due to
Arazy, Fisher and Peetre \cite{afp} (who gave an elementary proof of the upper estimate as well).
\item
Shirokov and Videnskii \cite{sv} generalized this result. They  showed that  for $1\le p,q \le \infty$ one has
$s_n(\mathcal{B}_{p,q}^{1/p}) \asymp n^{\max (1/p, 1/q)}$,
$t_n(\mathcal{B}_{p,q}^{1/p}) \asymp n^{\min (1/p, 1/q)}$.
\item
$s_n(\mathcal{B}_{p,p}^{0}) \asymp (\log n)^{1/p - 1/2}$, $1 \le p\le 2$. The estimate from above
follows from the following  inequality of Pekarskii \cite{pek} which is true for all rational functions $f$ of degree $n$:
$$
  \|f\|_{\mathcal{B }_{p,p}^{0}} \asymp \left(\int_{\D} |f'(z)|^p(1-|z|)^{p-1}\, dA(z)\right)^{1/p}
	\lesssim (\log n)^{1/p - 1/2} \|f\|_{H^p}, 
$$
where $1<p\le 2$ and $H^p$ is the Hardy space in the unit disc. For the case $p=1$ see \cite{bk22}. 
The lower estimate for $s_n(\mathcal{B}_{p,p}^{0})$ was proved in \cite{bk22} using rather involved
methods coming from \cite{bm}.
\item
In \cite{bhkz} Baranov, Hartz, Kayumov, and Zarouf 
obtained order-sharp estimates for the norms of Blaschke products in
the Besov spaces of zero smoothness $\mathcal{B}_{p,q}^{0}$:
 \end{itemize}

\begin{theorem} \cite[Proposition 10]{bhkz}
\label{T2}
$$
  s_n(\mathcal{B}_{p,q}^{0}) \asymp
 \begin{cases}
 (\log n)^{1/q-1/2}, & 1\le p,q\le 2, \\
 \smallskip
 1 , & 1\leq p\leq q\leq\infty, \ q\geq2,  \\
  \smallskip
  (\log n)^{1/q-1/p} & 1\leq q\leq p<\infty, \ p\geq2, \\
   \smallskip
 n^{1/q}, &  1\leq q<\infty, \ p=\infty.
 \end{cases}
  $$
\end{theorem}

Note that the dependence switches from a logarithmic to a power one when  we consider the case $p=\infty$.

In \cite{sv} the authors ask the question about the asymptotic of the quantities
$s_n(\mathcal{B}_{p,q}^{s})$, $t_n(\mathcal{B}_{p,q}^{s})$ for general $p,q,s$. Theorem~\ref{T2}  already
answered this question for $s_n(\mathcal{B}_{p,q}^{0})$. The following theorem treats  the case $s>0$:

\begin{theorem}
\label{T3}
Let $s>0$, $1\le p,q\le \infty.$ Then
 $$
 s_n(\mathcal{B}_{p,q}^{s}) \asymp
 \begin{cases}
 n^s, & 0<s<\frac{1}{p}, \\
 \smallskip
   n^{\max (1/p, 1/q)}, &  s=\frac{1}{p},  \\
  \smallskip
 \infty, & s>\frac{1}{p},
 \end{cases}
 \qquad
 t_n(\mathcal{B}_{p,q}^{s}) \asymp
 \begin{cases}
 0, & 0<s<\frac{1}{p}, \\
 \smallskip
   n^{\min (1/p, 1/q)}, &  s=\frac{1}{p},  \\
  \smallskip
 n^s, & \frac{1}{p} <s<1.
 \end{cases}
 $$
  \end{theorem}
 \medskip

A standard method to prove estimates from below is to use the duality.
Namely, one has $n\lesssim \|B\|_{\mathcal{B}_{p,q}^{s}} \|B\|_{\mathcal{B}_{p',q'}^{1-s}}$, where $1/p+1/p'=1$,
$1/q+1/q'=1$. However, in the case $s=0$ or $s=1$ this estimate does not necessarily lead to sharp results.
We now concentrate on the estimates from below for the $\mathcal{B}_{p,p}^{0}$ seminorm. Let
$$
I_p(B) = \int_{\D} (1-|z|^2)^{p-1} |B'(z)|^p \,dA(z)
$$
(note that $I_p(B) \asymp \|B\|^p_{\mathcal{B}_{p,p}^{0}}$). 
Let $B(z) = \sum_{k\ge 0} b_kz^k$. 
By the H\"older inequality
$$
I_p(B)^{1/p} I_q(B)^{1/q } \ge \int_{\D} (1-|z|^2) |B'(z)|^2 \,dA(z) =  \sum_{k\ge 1} \frac{k}{k+1}|c_k|^2,
\qquad \frac{1}{p}+\frac{1}{q}=1,
$$
whence 
\begin{equation}
\label{Duality}
 I_p(B)^{1/p} I_q(B)^{1/q } \ge \frac{1-|B(0)|^2}{2}, \qquad \frac{1}{p}+\frac{1}{q}=1.
\end{equation}

\begin{theorem}
\label{T4}
Let $B$ be a finite Blaschke product of degree $n$, $B(0)=a$.
Then
\begin{equation}
\label{gh1}
\int_0^{2\pi} \int_0^1 |B'(r e^{it})| \,dt \, dr \ge (1-|a|^2) \int_0^{2\pi} \frac{dt}{|1-a e^{it}|},
\end{equation}
and, in particular, there exists a numeric constant $c>0$ such that
$$
I_1(B) \ge c (1-|a|^2) \ln \frac{1}{1-|a|^2}, \qquad 1/2\le |a| <1;
$$
\begin{equation}
\label{gh2}
c (1-|a|^2)   \leq  I_p(B) \le C_p (1-|a|)^{p/2} \log^{1-p/2} (n+1),  \qquad  1 < p\le 2;
\end{equation}
\begin{equation}
\label{gh}
 c_p \log^{1-p/2} (n+1) (1-|a|)^{p/2} \leq  I_p(B) \leq C (1-|a|^2) , \qquad 2<p<+\infty.
\end{equation}
Here $c, C$ are positive numeric constants and $c_p, C_p$ are positive constants depending on $p$.
The estimates \eqref{gh1} and the upper estimate in \eqref{gh}  are sharp up to the constants.
 \end{theorem}

\section{Proof of Theorem \ref{T1}}

First we will prove two lemmas. We denote by $\mathbb{H}^+$ and $\mathbb{H}^-$ the upper and the lower half-planes
respectively. 

\begin{lemma}\label{Lemma1} {Let $g$ be holomorphic in the strip $\{\zeta=\xi+i\eta:\, |\eta|<y_0\}$, where
$y_0>0$, let $g(\{0< \eta <y_0\} \subset \mathbb{H}^+$ and let $g|_\mathbb{R}$ be an increasing bijection of $\mathbb{R}$
onto itself.
%Moreover, let $\Im g(\zeta)=0$, if $\Im \zeta=0$, and
% $$\lim_{\xi\to+\infty} g(\xi)=+\infty,\quad
%\lim_{\xi\to-\infty} g(\xi)=-\infty.$$ %где $\xi$ принимает вещественные значения.
If, for every $\zeta$ with $0<\Im \zeta<y_0$,
\begin{equation}
\label{0}
|g'(\zeta)|  \le \frac{\Im g(\zeta)}{\Im \zeta}\,,
\end{equation}
then $g(\zeta)=a\zeta+b$ for some real $a>0$ and $b$.}
\end{lemma}

\begin{proof} Direct calculations show that for every real  $\xi=\Re \zeta$ we have
$$
\frac{|g'(\xi+i\eta)|}{\Im g(\xi+i\eta)}- \frac{1}{\eta}\,=\,-\frac{\eta}{3}\,S_g(\xi)+ O(\eta^3),\quad \eta\to 0+,
$$
where 
$$
S_g=\Big( \frac{g''}{g'}\Big)'-\frac{1}{2}\Big(\frac{g''}{g'}\Big)^2
$$
denotes the Schwarzian derivative of $g$. From \eqref{0} it follows that $S_g(\xi)\ge0$, $\xi\in \mathbb{R}$.
As it is known (see, e.g. \cite[ch.VI]{golub}, \cite{kop_st}), the positive function $u(\xi)=1/\sqrt{g'(\xi)}$ satisfies the differential equation 
$$
u''(\xi)+(1/2)S_g(\xi)u(\xi)=0,
$$
therefore, $u''(\xi)\le 0$, $\xi\in \mathbb{R}$. But every positive concave function on $\mathbb{R}$ is constant. 
Thus,  $g'(\xi)\equiv a=\mbox{\rm const}$ and   $g(\xi)=a\xi +b$, $\xi\in \mathbb{R}$, moreover,  $a$, $b\in \mathbb{R}$ and $a>0$.
Then, by the identity theorem for analytic functions, $g(\zeta)=a\zeta+b$.
\end{proof}

\begin{lemma}\label{Lemma2}  {Let $f$ be holomorphic in an annulus $\{q<|z|<1/q\}$ 
for some $0<q<1$, let $f(\{q<|z|<1\})\subset \mathbb{D}$, and let
$f$ map the unit circle $\T$ bijectively onto itself. If
\begin{equation}\label{1}
|f'(z)|\le \frac{1-|f(z)|^2}{1-|z|^2},\qquad q<|z| <1,
\end{equation}
then $f$ is a Moebius automorphism of $\mathbb{D}$.} 
%--- $$f(z)=e^{i\alpha}\frac{z+a}{1+\overline{a}z}$$ для некоторого $a$, $|a|>1$ и $\alpha\in \mathbb{R}$.}
\end{lemma}

\begin{proof} Without loss of generality we can assume that $f(1)=1$. 
Let $\varphi(z) = i\frac{1+z}{1-z}$ be a conformal mapping of  $\mathbb{D}$ onto the upper half-plane such that $\varphi(1)=\infty$. Then $\varphi(\{q<|z|<1/q\})$  contains some strip 
$\{\zeta=\xi+i\eta:\ |\Im\zeta|<y_0\}$, $y_0>0$, and we can apply Lemma
\ref{Lemma1} to the function $g=\varphi\circ f\circ \varphi^{-1}$. 
Thus, we see that $g(\zeta) =a\zeta+b$, $a,b\in \mathbb{R}$, whence 
$f=\varphi^{-1}\circ g\circ \varphi$ is a Moebius automorphism of $\mathbb{D}$.
\end{proof}

%\textbf{Theorem~1.} \textit{Let $B$ a finite Blaschke product of order $n$. Then there exists a point $z\in \mathbb{D}$ such that
%\begin{equation}\label{2} |B'(z)|(1-|z|^2)\ge \frac{2n}{n+1}\left(\frac{n-1}{n+1}\right)^{(n-1)/2}.
%\end{equation}
%Moreover, we can take such point $z$ on the lemniscate} $L=\{|B(z)|=\rho\}$ where $\rho=\left(\frac{n-1}{n+1}\right)^{n/2}$.

%$$|B(z)|=\left(\frac{n-1}{n+1}\right)^{n/2}$$  и $$|B'(z)|(1-|z|^2)\ge n|B(z)|^{1-1/n}(1-|B(z)|^{2/n}).
%$$

Now we will prove Theorem~\ref{T1}. We can assume that $n>1$. Consider the function
$$
H(z)=\frac{|B'(z)|(1-|z|^2)}{ n|B(z)|^{1-1/n}(1-|B(z)|^{2/n})}
$$
on the lemniscate $L$. % $\{|B(z)|=\rho\}$, где $\rho=\left(\frac{n-1}{n+1}\right)^{n/2}$.

If $H(z)> 1$ at some point $z\in L$, then
$$
|B'(z)|(1-|z|^2)> n|B(z)|^{1-1/n}(1-|B(z)|^{2/n})=M_n,
$$
since $|B(z)|=\rho_n=\big( \frac{n-1}{n+1} \big)^{n/2}$, and we have the inequality~\eqref{Mn}.

It remains to show that if $H(z)\le 1$ for every $z\in L$, then
$B$ is $n$\,th power of some Moebius transform of the disc.
Extend $H$ to the boundary of the unit disk  by continuity,  putting $H(z)=1$, $z\in \partial \mathbb{D}$. 
Consider the compact set $A=\{z\in \mathbb{C}: |z|\le 1, |B(z)|\ge \rho_n\}$. We will show that then $H(z)\le 1$,  $z\in A$. 
Actually, $H$ is continuous on $A$, therefore, it attains its maximal value at some point $z_0\in A$.
Assume that $H(z_0)>1$.  Then $|z_0|<1$, and in some neighborhood $U$ of $z_0$ the function $H$ is smooth and $H(z)>1$. 
Then the function $\log H$ is also smooth on $U$ and attains at the point $z_0$ its maximal value. 

Let us show that 
$$
\Delta \log H(z)=\frac{4((H(z))^2-1)}{(1-|z|^2)^2}.
$$
Consider the function $g(z) = (B(z))^{1/n}$ which is locally well defined and analytic in the interior of $A$. Then
$$
H(z)=|g'(z)| \frac{1-|z|^2}{1-|g(z)|^2}.
$$
Note that $\Delta \log |g'(z)|  =\Delta \Re (\log g'(z)) =0$.
For an arbitrary analytic function $h$ we have
$$
\partial_z \log(1-|h|^2)
=-\frac{h'\overline h}{1-|h|^2}, \qquad
\partial_{\bar z} \partial_z\log(1-|h|^2) = 
-\frac{|h'|^2}{(1-|h|^2)^2}.
$$
Thus,
$$
\Delta \log H(z) = 4 \partial_{\bar z} \partial_z \log H(z)  =
 -\frac{4}{(1-|z|^2)^2} + \frac{4|g'(z)|^2}{(1-|g(z)|^2)^2} = \frac{4((H(z))^2-1)}{(1-|z|^2)^2}.
$$
Therefore, $\Delta \log H(z)>0$ in $U$, whence $\log H$ is a nonconstant subharmonic function in $U$. 
But such a function can not attain its maximal value  at an inner point $z_0$ of~$U$.

This contradiction proves  that $H(z)\le 1$,  $z\in A$. Then $H(z)\le 1$ in the annulus 
$\{q<|z|<1\}$ for some $0<q<1$.
We can fix $q$  so close to $1$ that all zeroes and poles of $B$ are 
outside the annulus $\{q\le |z|\le 1/q\}$. Then there is a single-valued branch $f$ of the analytic function $B^{1/n}$ in
$\{q < |z| < 1/q\}$. Indeed, if $B(z) =\prod_{k=1}^n \frac{z-a_k}{1-\bar a_k z}$, then
one define
$$
(B(z))^{1/n} = \exp\bigg(\log z+ \frac{1}{n} \sum_{k=1}^n \log (1-a_k/z)  - \frac{1}{n} \sum_{k=1}^n \log (1-\bar a_k z) \bigg),
$$
where $\log $ denotes the main branch of the logarithm. Moreover, $f$ maps 
the unit circle $\T$ bijectively onto itself. From $H(z)\le 1$ it follows that 
inequality \eqref{1} holds for $q<|z| <1$. 
By Lemma~\ref{Lemma2}, we conclude that $f$ is a Moebius automorphism of the unit disk and so
$$
B(z)=e^{i\beta} \bigg(\frac{z+a}{1+\overline{a}z}\bigg)^n, \qquad \beta\in \mathbb{R}, \ a\in \mathbb{D}.
$$

\section{Proof of Theorem \ref{T3}}

We start with the asymptotic for $s_n(\mathcal{B}_{p,q}^{s})$.
\medskip

{\bf Case 1: $s>1/p$.} In this case no uniform estimate is possible even for $n=1$ whence
$s_n(\mathcal{B}_{p,q}^{s}) = \infty$. Indeed, let $B(z) = \frac{z-a}{1-az}$, $1/2<a<1$, let $s>1/p$ and $m=[s]+1$.
Then
$$
B^{(m)}(z) = \frac{m! a^{m-1} (1-a^2)}{(1-az)^{m+1}}, \qquad
\int_0^{2\pi} |B^{(m)}(re^{it})|^p dt \asymp \frac{(1-a)^p}{(1-ar)^{pm+p-1}},
$$
and
$$
\int_a^{(a+1)/2} (1-r)^{mq - qs -1}\|B^{(m)}_r\|_{L^{p}(\mathbb{T})} \asymp (1-a)^{q/p - qs} \to \infty, \quad a\to 1-.
$$
The same argument applies to the Blaschke product $B(z) = z^{n-1}\frac{z-a}{1-az}$ of degree $n$.

{\bf Case 2: $0<s<1/p$.} In what follows we will use the estimate
\begin{equation}
\label{kho}
\int_0^{2\pi} |B'(re^{it})|^p dt \le \frac{2\pi n}{(1-r^2)^{p-1}},\qquad 0<r<1,
\end{equation}
which is obvious since $|B'(z)| \le (1-|z|^2)^{-1}$ and $\int_0^{2\pi} |B'(re^{it})| dt = 2\pi n$.
\medskip

For $1\le q<\infty$ we have, by the trivial
estimate $\|B'_r\|_{L^{p}(\mathbb{T})} \lesssim \frac{1}{1-r}$, that
$$
\int_0^{1-1/n}(1-r)^{q-qs-1} \|B'_r\|_{L^{p}(\mathbb{T})}^q dr \lesssim \int_0^{1-1/n}(1-r)^{-qs-1} dr \lesssim n^{qs},
$$
whereas, by \eqref{kho},
$$
\int_{1-1/n}^1 (1-r)^{q-qs-1} \|B'_r\|_{L^{p}(\mathbb{T})}^q dr \lesssim n^{q/p}
\int_{1-1/n}^1 \frac{(1-r)^{q-qs-1} }{(1-r)^{q-q/p}} dr\lesssim n^{qs}.
$$
We conclude that $s_n(\mathcal{B}_{p,q}^{s}) \lesssim n^s$.

It remains to consider the case $q=\infty$. It follows from inequalities  \eqref{kho} and $\|B'_r\|_{L^{p}(\mathbb{T})}
\lesssim \frac{1}{1-r}$ that $\|B'_r\|_{L^{p}(\mathbb{T})} \lesssim \frac{n^s}{(1-r)^{1-s}}$ whence
$\|B\|_{\mathcal{B}_{p,\infty}^{s}}\lesssim  n^s$. Note that in this case the estimate holds 
for $s=1/p$ as well.

The growth $n^s$ for $s_n(\mathcal{B}_{p,q}^{s})$ is sharp as is easily seen already from the example
$B(z) = z^n$. Indeed,
$$
\begin{aligned}
\int_0^1 (1-r)^{q-qs-1} \|B'_r\|_{L^{p}(\mathbb{T})}^q dr
& \asymp n^q \int_0^1 (1-r)^{q-qs-1} r^{q(n-1)} dr \\
& = n^q B(q-qs, qn-q+1) \asymp n^{qs},
\end{aligned}
$$
and, thus, $\|z^n\|_{\mathcal{B}_{p,q}^{s}} \asymp n^s$. Note that this estimate holds for any $p,q\in [1,\infty]$ and $s>0$.
\medskip

{\bf Case 3: $s=1/p$.} This case is proved in \cite{sv}. We include a proof (slightly different from the proof in \cite{sv})
for the sake of completeness. We have
$\|B\|_{\mathcal{B}_{p,p}^{1/p}} \asymp n^{1/p}$ by the results of Arazy, Fisher and Peetre \cite{afp}, while, as we have seen above,
$\|B\|_{\mathcal{B}_{p,\infty}^{1/p}}\lesssim  n^{1/p}$. If $p<q<\infty$, then,
$$
\int_0^1 (1-r)^{q-q/p-1} \|B'_r\|_{L^{p}(\mathbb{T})}^q dr \le \Big( \sup_{0\le r<1} (1-r)^{1-1/p} \|B'_r\|_{L^{p}(\mathbb{T})}\Big)^{q-p}
\int_0^1 (1-r)^{p-2} \|B'_r\|_{L^{p}(\mathbb{T})}^p dr \lesssim n^{q/p}.
$$
Sharpness of this estimate is also seen on $B(z) = z^n$.

Note that, by the Hardy--Littlewood inequality,
$$
\|B\|_{\mathcal{B}_{p,1}^{1/p}} = \int_0^1 (1-r)^{-1/p} \|B'_r\|_{L^{p}(\mathbb{T})} dr \lesssim \|B'\|_{H^1} \lesssim n,
$$
when $1<p<\infty$. If $1<q<p$, we write $q=\lambda+(1-\lambda)p $ and, by the H\"older inequality with exponents
$1/\lambda$ and $1/(1-\lambda)$ we obtain $\|B\|^q_{\mathcal{B}_{p,q}^{1/p}} \lesssim n$.
This estimate is again best possible. It follows from the computations for
one Blaschke factor $B(z) = \frac{z-a}{1-\overline{a}z}$ that $\|B\|_{\mathcal{B}_{p,q}^{1/p}} \asymp 1$. Considering a ``lacunary'' product
$B(z) = \prod_{j=1}^n\frac{z-a_j}{1-a_jz}$ with $a_j\in (0,1)$ tending to 1  sufficiently fast  gives the norm of order $n$.
Thus, for $0< s=1/p<1$ we have $s_n(\mathcal{B}_{p,q}^{1/p}) \asymp n^{\max (1/p, 1/q)}$.

It remains to consider the case $p=s=1$. By the results of \cite{afp} $\|B\|_{\mathcal{B}_{1,1}^{1}} = \int_{\D} |B''(z)| dA(z) \lesssim n$.
Also, it is easy to see that
$$
\int_0^{2\pi} |B''(r e^{it})| dt \lesssim \frac{1}{1-r} \int_0^{2\pi} |B'(\rho e^{it})| dt
\lesssim \frac{n}{1-r}, \qquad \rho = \frac{1+r}{2},
$$
whence
$$
\|B\|^q_{\mathcal{B}_{1,q}^{1}} = \int_0^1 (1-r)^{q-1} \|B''_r\|^q_{L^{1}(\mathbb{T})}\, dr \lesssim n^{q-1}
\int_{\D} |B''(z)| dA(z) \lesssim n^q.
$$
with an obvious modification for $q=\infty$. The sharpness of this inequality follows again from the example $B(z) = z^n$, $n\ge 2$.
\medskip

{\bf Estimates for $t_n(\mathcal{B}_{p,q}^{s})$.} Here we use a duality argument as in \cite{sv}. By the H\"older inequality
we have, for $1<q<\infty$ and $0<s<1$,
$$
\begin{aligned}
n & = \frac{1}{\pi} \int_0^1 \int_0^{2\pi} |B'(re^{it})|^2 dt\, rdr  \\
& \lesssim
\bigg(\int_0^1(1-r)^{q(1-s)-1} \|B'_r\|^{q}_{L^p(\mathbb{T})} dr \bigg)^{1/q}
\bigg(\int_0^1(1-r)^{q's-1} \|B'_r\|^{q'}_{L^{p'}(\mathbb{T})} dr \bigg)^{1/q'},
\end{aligned}
$$
that is, $n\lesssim \|B\|_{\mathcal{B}_{p,q}^{s}} \|B\|_{\mathcal{B}_{p',q'}^{1-s}}$, where $1/p+1/p'=1$,
$1/q+1/q'=1$. The same estimate holds when $p=s=1$ (see \cite[formula (2.7)]{sv}).

Now let $1/p<s <1$. Then $0<1-s<1/p'$ and so $\|B\|_{\mathcal{B}_{p',q'}^{1-s}}\lesssim n^{1-s}$. We conclude that
$\|B\|_{\mathcal{B}_{p,q}^{s}} \gtrsim n^s$. However, for $B(z) = z^n$ we have
$\|B\|_{\mathcal{B}_{p,q}^{s}} \asymp n^s$, and so $t_n(\mathcal{B}_{p,q}^{s}) \asymp n^s$.

If $0<s<1/p$, then the example $B(z) = \big(\frac{z-a}{1-az}\big)^n$ with $a\in(0,1)$, $a\to 1-$ shows that
$t_n(\mathcal{B}_{p,q}^{s}) =0$. Finally, for $s=1/p$ one has  $t_n(\mathcal{B}_{p,q}^{s}) \gtrsim n^{1-\max (1/p', 1/q')}
= n^{\min (1/p, 1/q)}$. The sharpness of this estimate follows when we consider $B(z) = z^n$ for $q \le p$ or
a lacunary product for $q>p$.
\qed

\section{Proof of Theorem \ref{T4}}

Without loss of the generality we can suppose that $a>0$. Obviously, we have
$$
\int_0^{2\pi}\int_0^1|B\rq{}(r e^{it})|\,dt \,dr \ge \int_0^{2\pi}\left|\int_0^1B\rq{}(r e^{it})\,dr\right| dt
= \int_0^{2\pi} |B(e^{it})-a|\,dt.
$$
Now let $S$ be the finite Blaschke product satisfying the identity
$$
B=\frac{S+a}{1+a S}.
$$
Then $S(0) =0$ and we have
$$
\begin{aligned}
 \int_0^{2\pi} |B(e^{it})-a|\,dt & = (1-a^2) \int_0^{2\pi} \frac{dt}{|1+a S(e^{it})|}= (1-a^2) \int_0^{2\pi} \frac{dt}{|\sqrt{1+a S(e^{it})}|^2} \\
 & =  (1-a^2) \int_0^{2\pi } \sum_{k,j=0}^\infty\binom{-1/2}{k} (S(e^{it}))^k \binom{-1/2}{j} (\overline{S(e^{it})})^j a^{k+j}\,dt \\
 & =  2\pi (1-a^2)  \sum_{k=0}^\infty\binom{-1/2}{k}^2 a^{2k} =  (1-a^2) \int_0^{2\pi} \frac{dt}{|\sqrt{1+a e^{it}}|^2}.
\end{aligned}
$$
Here we have used the fact that
$$
\frac{1}{2\pi} \int_0^{2\pi } (S(e^{it}))^k (\overline{S(e^{it})})^j dt=
\begin{cases} 0, & k \not= j,
\\ 1, & k=j.
\end{cases}
$$
This proves the estimate for $p=1$.
\medskip

Now we prove the upper estimate in \eqref{gh2}. Without loss of generality we can suppose that 
$a \ge 0$. We will use the following estimate obtained in \cite{Ric}:
\begin{equation} \label{f5.1}
\sum_{k=1}^\infty |b_k|^2 r^{2 k} \leq r^2 \frac{(1-a^2)^2}{1-a^2r^2},
\end{equation} where $b_k$  are the Taylor coefficients of $B$. This inequality follows from the fact that
$B=\frac{S+a}{1+a S}$ is subordinated to $\varphi(z) = \frac{z+a}{1+ az}$ and the 
Littlewood subordination theorem.

We have
$$
\begin{aligned}
\int_0^1\int_0^{2\pi}  (1-r)^{p-1}|B'(r e^{it})|^p \,dt \,dr 
& = \int_0^r \int_0^{2\pi}  (1-\rho)^{p-1}|B'(\rho e^{it})|^p \,dt \,d\rho \\
& +\int_r^1 \int_0^{2\pi}  (1-\rho)^{p-1}|B'(\rho e^{it})|^p \,dt \,d\rho  \\
& \leq \int_0^r \int_0^{2\pi}  (1-\rho)^{p-1}|B'(\rho e^{it})|^p \,dt \,d\rho+2\pi n(1-r),
\end{aligned}
$$ 
since $\int_{0}^{2\pi} |B\rq{}(\rho e^{it})| dt  \leq 2\pi n$.
From H\"older\rq{}s inequality and \eqref{f5.1} it follows that
$$
 \int_0^r \int_0^{2\pi}  (1-\rho)^{p-1}|B'(\rho e^{it})|^p\, dt \,d\rho \leq
\left(\int_0^r  \int_0^{2\pi}  (1-\rho) |B'(\rho e^{it})|^2\, dt \,d\rho\right)^{p/2}
\left(2\pi \int_0^{r} \frac{d\rho }{1-\rho}\right)^{1-p/2}
$$
$$
\leq C \left( \frac{(1-a^2)^2}{1-a^2r^2} \right)^{p/2}\log^{1-p/2} \frac{1}{1-r}.
$$

Now, we set $r=1-(1-a^2)^{p/2}/n$ and choose $k\ge 0$ such that
$a^2=1-1/n^k$. If $k \leq 2/(1-p/2)$, then
$$
\log\frac{1}{1-r^2} = \log\frac{1}{1-a^2}+\log n \le \Big(1 +\frac{kp}{2} \Big) \log n \lesssim \log n
$$
with the constants depending on $p$ only. Hence, 
$$
 \left( \frac{(1-a^2)^2}{1-a^2r^2} \right)^{p/2}\log^{1-p/2} \frac{1}{1-r}
\leq C_p (1-a^2)^{p/2}\log^{1-p/2} n.
$$
Suppose that $k > 2/(1-p/2)$. In this case we have
$$
 \left( \frac{(1-a^2)^2}{1-a^2r^2} \right)^{p/2}\log^{1-p/2} \frac{1}{1-r}
\leq (1-a^2)^{p/2 }\left( \frac{1-a^2}{1-r^2} \right)^{p/2}\log^{1-p/2} \frac{1}{1-r} 
$$
$$
\leq (1-a^2)^{p/2 } \big( n^{kp/2+1-k} \big)^{p/2} \Big(1 +\frac{kp}{2} \Big) \log n
\leq C_p  (1-a^2)^{p/2 }.
$$
Thus, the upper estimate in \eqref{gh2} is proved. The lower estimate in \eqref{gh} is a consequence of \eqref{Duality}.

Let  $p  \ge 2$. Then, using the Schwarz--Pick inequality $|B'(z)|(1-|z|^2) \leq 1$, we easily get
$$
\int_{\mathbb{D}} (1-|z|^2)^{p-1} |B'(z)|^p \, dA(z) \leq \int_{\mathbb{D}}(1-|z|^2) |B'(z)|^2\,dA(z) \leq 1-a^2.
$$
This proves the upper estimate in \eqref{gh} and the lower estimate in \eqref{gh2} in view of inequality \eqref{Duality}.

The estimates \eqref{gh1} and the upper estimate in \eqref{gh}  are sharp up to the constants.
It is easy to see that for $B(z) = \big(\frac{z-a}{1-\overline{a}z}\big)^n$ one has
$I_p(B) \asymp 1-|a|^2$ uniformly in $n$ and $a$. The sharpness of the upper estimate in \eqref{gh2} 
follows from the results of \cite{bk22}, where a Blaschke product of degree $n$
is constructed such that $\int_{\mathbb{D}} |B'(z)|\, dA(z)\ge c\sqrt{\log n}$ with
some constant $c>0$ independent of $n$.
\qed

\begin{remark}
{\rm We expect that the lower inequality in \eqref{gh} is sharp as well. From the results
of \cite{aan} one can deduce that $\inf_{B\in \mathfrak{B}_n} I_p(B)$
tends to 0 as $n\to\infty$ if $p>2$ (see Theorem 5 in \cite{bhkz} and its proof). }
\end{remark}

\noindent
{\bf AI tools disclosure.} The idea of the proof of Theorem \ref{T1} was suggested by ChatGPT Astra 6.2.
The final text is entirely written by the authors, who have independently verified all mathematical arguments and take full responsibility for its contents.

\bigskip

\noindent
Anton D. Baranov \\
Saint-Petersburg State University \\
Saint-Petersburg, 199178, Russia \\
e-mail: anton.d.baranov@gmail.com
\bigskip

\noindent
Andrei Yu. Dyutin \\
Kazan Federal University \\
Institute of Mathematics and Mechanics\\
 Kremlevskaya 18 \\
  420 008 Kazan, Russia\\
e-mail: anyudyutin@kpfu.ru
\bigskip

\noindent
Ilgiz R. Kayumov \\
Saint-Petersburg State University \\
Saint-Petersburg, 199178, Russia\\
and \\
Kazan Federal University \\
Institute of Mathematics and Mechanics\\
 Kremlevskaya 18 \\
  420 008 Kazan, Russia\\
e-mail: ikayumov@gmail.com>
\bigskip

\noindent
Semen R. Nasyrov \\
Kazan Federal University \\
Institute of Mathematics and Mechanics\\
 Kremlevskaya 18 \\
  420 008 Kazan, Russia\\
e-mail: semen.nasyrov@yandex.ru

\end{document}